\documentclass[a4paper]{article}
\usepackage{amsmath}
\usepackage[makeroom]{cancel}
\usepackage{amsfonts}
\usepackage{amssymb}
\usepackage{amsthm}
\usepackage{graphicx}
\usepackage[all,2cell]{xy}
\usepackage{todonotes}

\newtheorem{theorem}{Theorem}[section]

\newtheorem{ex:}[theorem]{Example}

\newtheorem{prop}[theorem]{Proposition}
\newtheorem{remark}[theorem]{Remark}

\numberwithin{equation}{section}

\newcommand{\Ss}{\mathbb S}
\newcommand{\Rr}{\mathbb R}
\newcommand{\Qq}{\mathbb Q}
\newcommand{\Zz}{\mathbb Z}

\newcommand{\Cc}{\mathbb C}

\newcommand{\Hh}{\mathbb H}

\newcommand{\rest}[1]{\Big{\vert}_{#1}}

\renewcommand{\d}{\mathrm d}
\renewcommand{\P}{\ensuremath{\mathcal{P}}}

\newcommand{\R}{\ensuremath{\mathcal{R}}}

\let\epsilon\varepsilon
\newcommand{\LA}{\ensuremath{\mathcal{LA}}}     

\newcommand{\XX}{\mathfrak X}           
\newcommand{\G}{\mathcal G}             
\renewcommand{\H}{\mathcal H}           
\newcommand{\Lie}{\mathcal{L}}          
\renewcommand{\gg}{\mathfrak{g}}        
\newcommand{\sso}{\mathfrak{so}}        
\newcommand{\ssu}{\mathfrak{su}}        
\newcommand{\ssp}{\mathfrak{sp}}        
\newcommand{\GL}{\operatorname{GL}}     
\newcommand{\SO}{\operatorname{SO}}     
\newcommand{\SU}{\operatorname{SU}}     
\newcommand{\Sp}{\operatorname{Sp}}     
\newcommand{\Spin}{\operatorname{Spin}} 
\DeclareMathOperator{\Img}{Im}          
\DeclareMathOperator{\Ad}{Ad}           

\newcommand{\ddt}[1]{\frac{d}{d #1}\Big{\vert}_{#1 =0}}			   

\begin{document}

\title{An explicit Lie 2-groupoid integrating $\Ss(\sso(4)^*)$ and Almeida-Molino lifts}
\author{Camilo Angulo \\
ca.angulo951@gmail.com}
\date{2026}
\maketitle

\begin{abstract}
The 5-sphere $S^5$ is a Poisson submanifold of $\sso(4)^*$ whose cotangent algebroid admits no integrating symplectic groupoid. We use the reduced holonomy groupoid of the foliation by Reeb orbits on the contact groupoid integrating the first jet algebroid of $S^5$ to construct a Lie 2-groupoid integrating its cotangent algebroid. We point out the relation with Almeida-Molino lifts. 
\end{abstract}



\section*{Introduction}
Symplectic groupoids were introduced to aid in the \emph{quantization} of Poisson manifolds \cite{CDW1987}. After Karasev and Maslov's \cite{KarasevMaslov1981,KarasevMaslov1984}, Alan Weinstein noted ``it seem[ed] that a suitably developed \emph{quantization theory} for symplectic groupoids should provide a tool for studying nonlinear commutation relations which is analogous to the use of topology and analysis on global Lie groups in the study of linear commutation relations'' \cite{Wei87}. The quantization scheme thus envisioned should bridge symplectic groupoids, the star products of deformation quantization \cite{Poisson0}, and the operator algebras of noncommutative geometry \cite{Con82}. Roughly speaking, one quantizes a Poisson manifold in two steps: First, by integrating it to a symplectic groupoid whose space of arrows gets geometrically prequantized, and then by choosing a compatible polarization to isolate a subgroupoid of Bohr--Sommerfeld leaves whose (twisted) convolution algebra yields the quantum algebra of observables.

\noindent This program has only been fully achieved in concrete examples. Weinstein recovered the irrational rotation algebras from the constant Poisson two-torus \cite{Wei91}, and with Ping Xu completely solved the prequantization step via central \(S^{1}\)-extensions \cite{WeinXu}. For linear Poisson structures on duals of Lie algebroids, the vertical polarization on the cotangent groupoid directly reproduces Renault's groupoid \(C^{*}\)-algebras \cite{Ren80,QuantLinPoisson}. Beyond regular cases, however, defining compatible polarizations and constructing their convolution algebras faces severe analytical obstructions -- such as the lack of canonical half-form corrections and the failure of singular leaf spaces to remain locally compact groupoids admitting Haar systems. Eli Hawkins formalized a general notion of groupoid polarizations \cite{Haw08} while noting these difficulties that prevent a complete general construction. More recently, Bonechi, Ciccoli, Qiu, Staffolani, and Tarlini bypassed these obstructions by exploiting multiplicative integrable systems and the integrability of the modular function \cite{BCST12,BCQT14}. They construct tractable singular polarizations whose Bohr--Sommerfeld leaf spaces form \'etale groupoids and quantize thereby non-trivial Poisson homogeneous spaces such as the standard Podle\'s sphere and complex projective spaces.

\noindent In particular examples, symplectic groupoids have also fulfilled their promise of connecting geometric and formal deformation quantization. Bischoff and Gualtieri realized the noncommutative homogeneous coordinate ring of compact toric K\"ahler manifolds with $R$-matrix holomorphic Poisson structures by lifting generalized complex branes to coisotropic A-branes in the integrating real symplectic groupoid equipped with a multiplicative holomorphic polarization \cite{BG22}. Meanwhile, Cabrera and collaborators showed that (local) symplectic groupoids govern the semiclassical ingredients of Kontsevich's star product, with generating functions recovering its tree-level part \cite{Cab22} and associative half-densities capturing higher-order semiclassical factors \cite{CL26}. Alongside their central r\^ole in Morita equivalence \cite{Xu91} and Poisson manifolds of compact types \cite{pmct1,pmct2,pmct3}, these successes show that whenever a symplectic groupoid exists, its global geometry unlocks insights invisible at the infinitesimal level. Nevertheless, it is known that smooth symplectic groupoids are not always available \cite{CF04}, motivating a serious look at alternative integrations such as contact groupoids \cite{crainic_zhu,Nos:2021}, stacky Lie groupoids \cite{StackyInt,PoissonZhu}, and Lie 2-groupoids \cite{zhu}.

\noindent In this article, we consider a particularly nice and simple example of a Poisson manifold for which no symplectic groupoid is available and construct a \textbf{symplectic 2-groupoid} integrating it. Constructing explicit symplectic groupoids and carrying out their quantization in concrete, nonlinear examples remains notoriously difficult. As we explain in detail, the 5-sphere $S^5$ carries the structure of a Poisson manifold when regarded as the unit sphere in $\sso(4)^*$ (with respect to an $\Ad$-invariant inner product). This Poisson $S^5$ is known to admit no symplectic groupoid integrating it, but there is a \textbf{contact groupoid} that induces its structure. The precise obstruction for the existence of a symplectic groupoid depends on the group of periods of the regular coadjoint orbits of $\sso(4)^*$. Indeed, these regular coadjoint orbits are always isomorphic to $S^2\times S^2$ and their symplectic forms may have dense group of periods. This type of example appears in~\cite{Androulidakis}, where a certain \textbf{lifting procedure} is prescribed (see Theorem~\ref{Theo:Androulidakis}). Inspired by the seeming resemblance between the \emph{contact lift} and the individual lifts for the coadjoint orbits with dense group of periods, we found the correspondence of Theorem~\ref{Theo:main}, in which the topological groupoid of cotangent paths modulo cotangent homotopy gets realized as a finite dimensional quotient. 

\noindent We defer the general theory relating the \emph{lifts} of~\cite{Androulidakis} and the contact geometry of Jacobi manifolds to a future paper. The focus of the present note is the explicitness of the integrating Lie 2-groupoid, available due to its natural quaternionic ambient. In this sense, the present article should be taken as echoing \cite{BCST12} (or those of the type of~\cite{LiuXu1992}) in that the symmetry of the particular example at hand allows for an explicit solution. We also hope to make use of this explicitness in a subsequent exploration of the quantization of $S^5$. We balance this focus with a relatively self-contained exposition.

\noindent The paper is organized as follows: Section~\ref{sec:Pre} contains preliminaries on quaternions and the Lie groups we use throughout. Subsection~\ref{ssec:Poisson} collects results concerning Poisson geometry, Lie algebroids, and their integrability. We also introduce our main object of study as an example of a non-integrable Lie algebroid. Subsection~\ref{ssec:Jacobi} contains the necessary tools from contact geometry. Section~\ref{sec:main} explains the topological theory of integration, the relation of our example with~\cite{Androulidakis}, and states the main result, Theorem~\ref{Theo:main}. Section~\ref{sec:3} concludes with the explicit construction of a Lie 2-groupoid in three steps: Subsection~\ref{ssec:Duskin} explains the \emph{higher perspective} and provides a first approximation out of a crossed module of Lie groupoids; Subsection~\ref{ssec:Reeb} lays down explicitly the foliation groupoid of the Reeb foliation; lastly, in Subsection~\ref{ssec:Trans}, the heart of the article, after stating some results concerning the transversals one may hope to construct, an explicit transversal is exposed. We use the transversal to the desired Lie 2-groupoid and prove it is symplectic.

\paragraph{Acknowledgments.} The author would like to thank the hospitality of both Georg-August Universit\"at G\"ottingen and IMPA, where this work was carried out. The author is also grateful to Joel Villatoro for pointing him to~\cite{Androulidakis} during GEOQUANT 2021, and to Daniel \'Alvarez for suggesting the construction of Subsection~\ref{ssec:Duskin}. 

\paragraph{Notational conventions:} Throughout, given a vector space or bundle $V$ endowed with a metric $\vert\cdot\vert$, we denote $\Ss(V)$ the unit sphere $\lbrace v\in V\mid \vert v\vert=1\rbrace$. $V^*$ stands, as usual, for the dual of $V$; we convene the evaluation of $\vartheta\in V^*$ at $v\in V$ to be written as $\langle\vartheta\vert v\rangle$. When $V$ is a vector space and $M$ is a manifold, $\underline{V}_M$ denotes the trivial vector bundle $M\times V$. If $G$ is a group or a groupoid, $\texttt{L}_g$ stands for the left multiplication by $g\in G$.


\section{Preliminaries}\label{sec:Pre}
Famous among the number systems, the \textbf{quaternions} $\Hh$ is a real four-dimensional vector space generated by $1$ and three imaginary units $i$, $j$ and $k$, subject to the relation: 
$$ijk=-1. $$
In the sequel, we use the quaternions as a convenient background where all of our equations take place. We start by defining the \textbf{imaginary quaternions} $\Im(\Hh)$ to be the three-dimensional space generated by $\lbrace i,j,k\rbrace$. As with complex numbers, quaternions come with a \textbf{conjugation} involution that changes the sign of the imaginary part; in symbols, if $q=a+bi+cj+dk\in\Hh$ for some $a,b,c,d\in\Rr$,
$$q^*:=a-bi-cj-dk.$$
This defines too a natural positive-definite $\Hh$-valued bilinear form on $\Hh$, $\langle q_0,q_1\rangle=q_0^*q_1$ whose real part is an inner-product and that, in order, induces a norm $\vert q\vert=\sqrt{qq^*}$. 
The \textbf{hyperunitary group} is the space of invertible matrices preserving $\langle \cdot,\cdot\rangle$, that is
$$\Sp(1):=\lbrace q\in \GL_1(\Hh)\mid qq^*=1\rbrace=\Ss(\Hh).$$
One can economically write $\Hh$ as a complex two-dimensional vector space generated by $1$ and an additional imaginary unit $j$. Because multiplication in the quaternions is not commutative, one needs to be careful and decide whether to multiply to the left or to the right; we convene that $\Hh=\Cc\oplus\Cc j$. In this case, if $q=z+wj\in\Hh$ for some $z,w\in\Cc$, one can compute $q^*=\overline{z}-wj$ and, respectively, $\vert q\vert=\sqrt{\vert z\vert^2+\vert w\vert^2}$. 
Using this presentation, one can explicitly see that there is a Lie group isomorphism 
$$z+wj\longmapsto\begin{pmatrix}  z & w\\   -\overline{w} & \overline{z}\end{pmatrix}$$
between $\Sp(1)$ and the group of determinant 1 complex unitary $2\times 2$ matrices, $\SU(2)$. Much in the same fashion that U$(1)=\Ss(\Cc)\subset\Cc$ has Lie algebra $\Im(\Cc)$, the Lie algebra $\ssp(1)$ of $\Sp(1)$ is $\Im(\Hh)$ together with the natural Lie bracket given by the commutator. Under this lens, it is easy to define the \textbf{quaternionic exponential}, for $x\in\Im(\Hh)$, $$e^x:=\cos\vert x\vert+\frac{x}{\vert x\vert}\sin\vert x\vert\in\Sp(1).$$

\noindent Note in fact that $\Sp(1)$ acts by conjugation on the sphere of square roots of $-1$, $\Ss(\Im(\Hh))\cong S^2$, thus yielding a representation $\Sp(1)\longrightarrow \SO(3)$ on the group of determinant 1 real orthogonal $3\times 3$ matrices. Since any unit quaternion and its negative yield the same conjugation, this representation is a double cover and we conclude that $\Spin(3)=\Sp(1)$. This is the exceptional isomorphism $\ssu(2)\cong\sso(3)\cong\ssp(1)$ corresponding to the Dynkin diagram identity $A_1=B_1=C_1$. Moreover, picking any square root of $-1$, $x\in\Ss(\Im(\Hh))$, one gets a Hopf fibration
\begin{equation}\label{Eq:Hopf}
    \xymatrix{
    q_x:\Sp(1) \ar[r] &\Ss(\Im(\Hh)):g \ar@{|->}[r] &  gxg^*
    }
\end{equation}
The generic fibre over $y\in\Ss(\Im(\Hh))$ is $q_x^{-1}(y)=\lbrace g\in\Sp(1)\mid gx=yg\rbrace$, which can be seen to be isomorphic to $\Cc\cap\Ss(\Hh)\cong\Ss(\Cc)$, e.g., by considering the case $x=y=i$.

${}$

\noindent In a similar fashion, one may consider the action of $\Sp(1)\times\Sp(1)$ on the unit sphere $\Ss(\Hh)$, given by  
$$(g,h)\bullet q:=gqh^*,$$
where $(g,h)\in\Sp(1)\times\Sp(1)$ and $q\in\Ss(\Hh)$, which, in order, yields a representation $\Sp(1)\times\Sp(1)\longrightarrow \SO(4)$. Once again, this action is invariant under the obvious action by $\Zz_2$, implying that the representation is a double cover and that $\Spin(4)=\Sp(1)\times\Sp(1)$. The immediate consequence is the exceptional isomorphism $\ssu(2)\oplus\ssu(2)\cong\sso(4)$ corresponding to the Dynkin diagram identity $A_1\times A_1=D_2$. 

\subsection{Poisson geometry}\label{ssec:Poisson}
A \textbf{Poisson bracket} on a manifold $M$ is a Lie bracket $\lbrace\cdot,\cdot\rbrace$ on its space of smooth functions $C^\infty(M)$, that is further required to be a derivation in each of its entries. Because of the latter property, associated to each function $\phi\in C^\infty(M)$, there is a \textbf{Hamiltonian vector field}, $X_\phi:=\lbrace \phi,\cdot\rbrace\in\XX(M)$. The Jacobi identity of the Poisson bracket implies that this construction yields a Lie algebra homomorphism in that $[X_\phi,X_\psi]=X_{\lbrace\phi,\psi\rbrace}$, for all $\phi,\psi\in C^\infty(M)$. As a consequence, Hamiltonian vector fields define a (singular) involutive distribution that \emph{integrates} to a singular foliation of $M$. Moreover, the Poisson bracket induces a \textbf{symplectic form} $\omega_S\in\Omega^2(S)$ on each leaf $S\subseteq M$ of this foliation; indeed, $$\omega_S(X_\phi,X_\psi):=\lbrace\phi,\psi\rbrace\rest{S}$$ 
is closed and non-degenerate on $S$. 
Poisson manifolds represent classical mechanical systems. Given a Hamiltonian function $H$ on a Poisson manifold, dynamics is determined by the Hamiltonian vector field $X_H$, the integral curves of which remain entirely within a single symplectic leaf. One interprets the symplectic leaves, thus, as the phase spaces on which Hamiltonian systems evolve.

${}$

\noindent Linear Poisson brackets are among the first Poisson brackets that Sophus Lie studied \cite{Lie}. These gave rise to what we now refer to as Lie algebras \cite{marsden}: Let $\gg$ be a Lie algebra, then there is a Poisson bracket on the dual space $\gg^*$ given by
\begin{align}\label{Eq:linBracket}
    \lbrace\phi,\psi\rbrace_{\textnormal{lin}}(\xi) & :=\langle\xi\vert[d_\xi\phi,d_\xi\psi]_{\gg}\rangle, 
\end{align}
for $\phi,\psi\in C^\infty(\gg^*)$ and $\xi\in\gg^*$. The bracket~\eqref{Eq:linBracket} is called \emph{linear}, because the bracket of two linear functions (two elements of $\gg$) yields a linear function (their bracket). Because of the scope of this note, let us analyze the case $\gg=\ssp(1)$.

\noindent Let us fix the basis $\lbrace i,j,k\rbrace$ for $\ssp(1)$, and take these as global coordinate functions for $\ssp(1)^*$. Their associated Hamiltonian vector fields are
\begin{align*}
    X_i=\lbrace i,\cdot\rbrace_{\textnormal{lin}} & =2(k\partial_j-j\partial_k), \\
    X_j=\lbrace j,\cdot\rbrace_{\textnormal{lin}} & =2(i\partial_k-k\partial_i), \\
    X_k=\lbrace k,\cdot\rbrace_{\textnormal{lin}}=\frac{1}{2}\lbrace\lbrace i,j\rbrace_{\textnormal{lin}},\cdot\rbrace_{\textnormal{lin}} & =\frac{1}{2}[X_i,X_j]=2(j\partial_i-i\partial_j).
\end{align*}
It is apparent from these formulas, that $X_a$ is an infinitesimal rotation around the $a$-axis, for $a\in\lbrace i,j,k\rbrace$; therefore, they foliate $\ssp(1)^*$ by concentric spheres $S^2_r:=\lbrace \xi\in\ssp(1)^*\mid \langle\xi\vert i\rangle^2+\langle\xi\vert j\rangle^2+\langle\xi\vert k\rangle^2=r^2 \rbrace$ with $r>0$ and the origin $\lbrace0\rbrace$. For $r>0$, the symplectic form $\omega_r\in\Omega^2(S^2_r)$ is easily computed to be $\omega_r=\frac{1}{2r^2}\omega_0\rest{S^2_r}$, where $\omega_0\in\Omega^2(\ssp(1)^*)$ is the standard area form $$\omega_0=idj\wedge dk+jdk\wedge di+kdi\wedge dj.$$ 

\noindent The Poisson geometry of $(M,\lbrace\cdot,\cdot\rbrace)$ can be nicely encoded in the data of a \textbf{Lie algebroid} structure on $T^*M$. Recall that a Lie algebroid is an anchored vector bundle $\rho:A\to TM$ together with a Lie bracket $[\cdot,\cdot]_A$ on the space of sections $\Gamma(A)$ that verifies the Leibniz rule 
$$[\alpha,f\beta]_A=f[\alpha,\beta]_A+(\Lie_{\rho(\alpha)}f)\beta,\quad\textnormal{for }\alpha,\beta\in\Gamma(A), f\in C^\infty(M).$$
It follows from this definition that the map $\rho$ defines a Lie algebra homomorphism at the level of sections; thus, the \textbf{anchor distribution} $\rho(\Gamma(A))$ defines a singular involutive distribution that integrates to a singular foliation of $M$. Furthermore, at each $p\in M$, $\gg_p(A):=\ker(\rho_p)$ inherits a Lie algebra structure given by 
$$[a,b]_p:=[\tilde{a},\tilde{b}]_A(p),\quad\textnormal{for }a,b\in\gg_p(A),$$
where $\tilde{a},\tilde{b}\in\Gamma(A)$ are any pair of sections that respectively extend $a$ and $b$ at $p$. We refer to $(\gg_p(A),[\cdot,\cdot]_p)$ as the \textbf{isotropy Lie algebra} of $A$ at $p$. It is important to note that, if $p_0,p_1\in M$ belong to the same leaf $S$ of the foliation integrating the anchor distribution, parallel transport along $S$ defines a Lie algebra isomorphism between $\gg_{p_0}(A)$ and $\gg_{p_1}(A)$.  

\noindent Define the \textbf{cotangent algebroid} of $(M,\lbrace\cdot,\cdot\rbrace)$ by the anchor $\pi^\sharp:T^*M\to TM:\phi d\psi\mapsto \phi X_\psi$ together with the unique extension of the bracket $[d\phi,d\psi]_{T^*M}=d\lbrace\phi,\psi\rbrace$ by the Leibniz rule. Then, tautologically, the foliation by symplectic leaves coincides with the foliation of the cotangent algebroid. Moreover, if $S$ is the symplectic leaf through $p\in M$, the non-degeneracy of the symplectic form implies $\gg_p(T^*M)$ is isomorphic to the conormal space $\nu_p^*(S):=(T_pM/T_pS)^*$. For a regular point $p\in M$, the existence of foliation charts implies $\gg_p(T^*M)$ is abelian, thus making $\gg_p(T^*M)\cong\nu_p^*(S)$ into an actual isomorphism of Lie algebras. 

\noindent Lie algebroids are the infinitesimal counterparts of \textbf{Lie groupoids}, and there is a Lie functor extending the one that takes a Lie group to its corresponding Lie algebra. Unlike this classical correspondence, it is known that not every Lie algebroid belongs to the essential image of the Lie functor \cite{AlmeidaMolino,CF2}. The precise obstruction theory is laid out in \cite{CF2}, whereas the specialization to the case of cotangent algebroids of Poisson manifolds is explained in \cite{CF04}. Ultimately, the \emph{integrability} of a given Lie algebroid $A$ over $M$ is controlled by its \textbf{monodromy groups}. If $S$ is the leaf through $p\in M$ integrating the anchor distribution, the monodromy group at $p$, $\mathcal{N}_{p}(A)$ is defined as the image of a certain connecting group homomorphism $\partial:\pi_2(S,p)\to\mathfrak{z}(\gg_p(A))$. The theorem thus states:
\begin{theorem}[Theorem 4.1. in \cite{CF2}]\label{Theo:CF}
    A Lie algebroid $A$ over $M$ is integrable if and only if its monodromy groups are \emph{locally uniformly discrete}.
\end{theorem}
\noindent \textbf{Local uniform discreteness} is a two-fold obstruction that entails a \emph{longitudinal} and a \emph{transverse} part. Monodromy groups are leaf-invariant, that is, if $p_0$ and $p_1$ belong to the same leaf $S$ of the anchor distribution, $\pi_2(S,p_0)\cong \pi_2(S,p_1)$, the isotropy Lie algebras are isomorphic, so are their centers, and, as it turns out, $\mathcal{N}_{p_0}(A)\cong\mathcal{N}_{p_1}(A)$. The \textbf{longitudinal obstruction} demands that, at each leaf, the groups $\mathcal{N}_{p}(A)$ themselves be discrete in (either) $\mathfrak{z}(\gg_p(A))$ (or in the fibre $A_p$ over $p\in M$); the \textbf{transverse obstruction} demands that $\lim\inf_{y\to x} \delta(y)>0$, where $\delta$ measures the distance from zero to the nonzero monodromy --- roughly, when moving continuously across leaves of the same dimension, the monodromy groups keep their rank constant. In this note, we only deal with the longitudinal obstruction. 

\noindent To compute the monodromy groups we employ the useful mechanism of Lemma 3.6. in \cite{CF2}, which, in the case of cotangent algebroids, specializes to a characterization of the monodromy groups in terms of the transverse variations of symplectic areas of spheres along the transverse direction to the symplectic leaves. To set it up, let $(M,\lbrace\cdot,\cdot\rbrace)$ be a Poisson manifold and let $(S,\omega_S)$ be the symplectic leaf through $p\in M$. If $\sigma:S^2\to S$ is a 2-sphere whose north pole $p_N$ lies at $p$, the symplectic area of $\sigma$ is given, as usual, by 
$$A_{\omega_S}(\sigma):=\int_{S^2}\sigma^*\omega_S.$$
Consider now a smooth family of such spheres $\sigma_\tau:S^2\to M$ parameterized by $\tau\in(-\varepsilon,\varepsilon)$, where $\sigma_0=\sigma$, and such that $\sigma_\tau(S^2)$ is contained in a single symplectic leaf for each fixed $\tau$. The \textbf{transversal variation} of $\sigma_\tau$ (at $\tau=0$) is the class modulo $T_pS$ of the tangent vector at $p$ of the curve $\sigma_\tau(p_N)$ traced by the images of the north pole, that is
$$var_\nu(\sigma_\tau):=\left[\ddt{\tau}\sigma_\tau(p_N)\right]\in\nu_p(S).$$
As it turns out $A'_{\omega_S}(\sigma)\in\nu^*_p(S)$ given by
$$\langle A'_{\omega_S}(\sigma)\vert var_\nu(\sigma_\tau)\rangle:=\ddt{\tau}A_{\omega_S}(\sigma_\tau)$$
only depends on the homotopy class of $\sigma$ and on $var_\nu(\sigma_\tau)$. 
\begin{prop}[Proposition 5. in \cite{CF04}]\label{Prop:monodromy}
    Let $(M,\lbrace\cdot,\cdot\rbrace)$ be a Poisson manifold whose cotangent algebroid has constant rank anchor $\pi^\sharp:T^*M\to TM$, and let $(S,\omega_S)$ be the symplectic leaf through $p\in M$. Then, the isotropy Lie algebras assemble in a vector bundle $\ker(\pi^\sharp)\cong\nu^*(\Img(\pi^\sharp))$ and 
    $$\mathcal{N}_p(T^*M) = \lbrace A'_{\omega_S}(\sigma)\mid\sigma\in\pi_2(S,p)\rbrace.$$
\end{prop}
\noindent To exemplify, let us compute the monodromy groups of the cotangent algebroid of $\ssp(1)^*$. Note, however, that Proposition~\ref{Prop:monodromy} only applies to \textbf{regular} Poisson manifolds, so, in order to use it, one must remove $\lbrace 0\rbrace\subset\ssp(1)^*$. This change is immaterial, as $\lbrace 0\rbrace$ has no $\pi_2$ and, in fact, $\gg_0(T^*\ssp(1)^*)=\ssp(1)$ which is centerless; therefore, $\mathcal{N}_0(T^*\ssp(1)^*)$ is trivial. For any $x\in S^2_r$ with $r>0$, $\pi_2(S^2_r,x)\cong\Zz$; moreover, since the normal space to the foliation is generated by the radial vector field, $\mathfrak{z}(\gg_x(T^*\ssp(1)^*))=\gg_x(T^*\ssp(1)^*)\cong\Rr dr$. Hence, from
\begin{align}\label{Eq:sympAreaSp1}
    A_{\omega_r}(n) & :=n\int_{S^2_r}\omega_r=n\int_{S^2_r}\frac{1}{2r^2}\omega_0\rest{S^2_r}=\frac{n}{2r}\int_{S^2_r}\frac{\omega_0}{r}\rest{S^2_r}=2\pi nr,
\end{align}
together with Proposition~\ref{Prop:monodromy}, one sees that 
$$\mathcal{N}_x(T^*\ssp(1)^*) = dA_{\omega_r}(\Zz)=2\pi\Zz dr\leq \Rr dr.$$
Theorem~\ref{Theo:CF} now implies the cotangent algebroid of $\ssp(1)^*$ is integrable. In fact, similar to the case of Lie groups and Lie algebras, one can describe all the Lie groupoids whose source fibres are connected and whose algebroid is isomorphic to $T^*\ssp(1)^*$ as quotients of the \textbf{cotangent groupoid} of $\Sp(1)$. Using either right or left trivialization, one can realize this groupoid as the \textbf{transformation groupoid} for the coadjoint action of $\Sp(1)$ on $\ssp(1)^*$,
\begin{equation}\label{Eq:cotGpd}
    \xymatrix{\Sp(1)\ltimes\ssp(1)^* \ar@<-0.5ex>[r]\ar@<0.5ex>[r] & \ssp(1)^*.}
\end{equation}
An arrow $(g;x)\in\Sp(1)\times\ssp(1)^*$ has source $x$ and target $\Ad^*_g x$. Multiplication is multiplication of the group components, in the order dictated by composition. In this presentation, it is easy to recognize the isotropy Lie algebra at $x\in S^2_r\subset\ssp(1)^*$ any given point as the Lie algebra of the stabilizer subgroup of the coadjoint action of $\Sp(1)$ on $\ssp(1)^*$, which, in order, coincides with the fibre $q_x^{-1}(x)=(\Rr\oplus\Rr x)\cap\Sp(1)=\lbrace\cos\tau+\frac{x}{r}\sin\tau\mid\tau\in\Rr\rbrace$ of a Hopf fibration of the type~\eqref{Eq:Hopf}. It also makes it obvious that the symplectic leaves are but the coadjoint orbits together with their Kirillov-Kostant–Souriau symplectic forms (see, e.g.~\cite{marsden}).

\paragraph{A non-integrable Lie algebroid ---} Consider the cotangent algebroid of the 5-sphere $S^5$ taken as the Poisson submanifold $\Ss(\sso(4)^*)\subset(\sso(4)^*,\lbrace\cdot,\cdot\rbrace_{\textnormal{lin}})$. Using an $\Ad$-invariant metric and the exceptional isomorphism $\sso(4)\cong\ssp(1)\oplus\ssp(1)$, we identify $S^5$ henceforth with
$$S^5\cong\lbrace(x,y)\in\ssp(1)\oplus\ssp(1)\mid \vert x\vert^2+\vert y\vert^2=1\rbrace.$$
That $S^5$ is indeed a Poisson submanifold follows from the fact that the squared norm is a \textbf{Casimir}, i.e., it belongs to the center of the Lie algebra $(C^\infty(\sso(4)^*),\lbrace\cdot,\cdot\rbrace_{\textnormal{lin}})$. Alternatively, one can verify that $S^5$ is a union of symplectic leaves; indeed, 
$$S^5=\bigsqcup_{r^2+s^2=1}S^2_r\times S^2_s.$$
Note that $S^5$ is not a regular Poisson manifold because the symplectic leaves through $(x,0),(0,y)\in S^5$ are $S^2\times\lbrace 0\rbrace$ and $\lbrace 0\rbrace\times S^2$, respectively; whereas, letting $r=\vert x\vert$, $s=\vert y\vert$ and $rs>0$, the symplectic leaf through $(x,y)\in S^5$ is $S^2_r\times S^2_s$.

\noindent The monodromy groups $\mathcal{N}_{(x,0)}(T^*S^5)$ and $\mathcal{N}_{(0,y)}(T^*S^5)$ are trivial, because the isotropy Lie algebras at $(x,0),(0,y)\in S^5$ are computed to be isomorphic to the centerless $\ssp(1)$. We remove the subregular strata $(S^2\times\lbrace 0\rbrace)\sqcup(\lbrace 0\rbrace\times S^2)\subset S^5$ to use Proposition~\ref{Prop:monodromy}, and let $(x,y)\in S^2_r\times S^2_s$. We parametrize the leaf space by $\theta\in(0,\pi/2)$ with $r=\cos\theta$ and $s=\sin\theta$, so that,  $\mathfrak{z}(\gg_{(x,y)}(T^*S^5))=\gg_{(x,y)}(T^*S^5)\cong\Rr d\theta$. Now, $\pi_2(S^2_r\times S^2_s,(x,y))\cong\pi_2(S^2_r,x)\times\pi_2(S^2_s,y)\cong\Zz\oplus\Zz$; hence, writing the leafwise symplectic form as $\omega_{\theta}=\textnormal{pr}_1^*\omega_r+\textnormal{pr}_2^*\omega_s\in\Omega^2(S^2_r\times S^2_s)$, the symplectic area function turns into 
\begin{align}\label{Eq:sympAreaSo4}
    A_{\omega_\theta}(m,n) & :=m\int_{S^2_r}\omega_r+n\int_{S^2_s}\omega_s=2\pi(mr+ ns).
\end{align}
Consequently, as $dr=-sd\theta$ and $ds=rd\theta$, 
\begin{align*}
    \mathcal{N}_{(x,y)}(T^*S^5) & = dA_{\omega_\theta}(\Zz\oplus\Zz)=2\pi\Zz dr+2\pi\Zz ds \\
        & =2\pi(\Zz s+\Zz r)d\theta\leq \Rr d\theta,
\end{align*}
which is discrete if and only if $s/r\in\Qq$. Thus, by Theorem~\ref{Theo:CF}, the cotangent algebroid of $S^5$ is longitudinally obstructed and is not integrable.

\subsection{Jacobi and contact geometry}\label{ssec:Jacobi}
The geometry of a Poisson manifold $(M,\lbrace\cdot,\cdot\rbrace)$ can be alternatively encoded in a different Lie algebroid structure, this time, on its bundle of first jets $J^1M:=J^1(\underline{\Rr}_M)$. The \textbf{first jet algebroid} of $(M,\lbrace\cdot,\cdot\rbrace)$ is defined by the anchor $\pi^\sharp:J^1M\to TM:\phi j^1\psi\mapsto \phi X_\psi$ together with the unique extension of the bracket $[j^1\phi,j^1\psi]_{J^1M}=j^1\lbrace\phi,\psi\rbrace$ by the Leibniz rule. Clearly, the foliation by symplectic leaves coincides too with the foliation of the first jet algebroid. However, this time around, if $S$ is the symplectic leaf through $p\in M$, $\gg_p(J^1M)$ is a one-dimensional extension of $\gg_p(T^*M)$ isomorphic to $\Rr\oplus\nu_p^*(S)$; in fact, the cotangent algebroid itself is a quotient of the first jet algebroid by an isotropic line bundle:
\begin{equation}\label{Eq:jetSqce}
    \xymatrix{(0)\ar[r] & \underline{\Rr}_M \ar[r] & J^1M \ar[r]^{q} & T^*M \ar[r] & (0).}
\end{equation}
In general, after splitting $q$, $J^1M\cong\underline{\Rr}_M\oplus T^*M$ and the first jet of $\phi\in C^\infty(M)$ corresponds to $(\phi,d\phi)$.
To consider the first jet algebroid as opposed to the cotangent one is the approach of \textbf{Jacobi manifolds} (see, e.g.~\cite{Jacobi}). Similar to Proposition~\ref{Prop:monodromy}, there is a specialization of the mechanism to compute the monodromy groups of Lemma 3.6. in \cite{CF2}, tailored for the case of first jet algebroids. In one sentence, the monodromy groups are computed in terms of the first jets of the transverse variations of symplectic areas of spheres along the transverse direction to the symplectic leaves. 
\begin{prop}[Lemma 4.4. in \cite{crainic_zhu}]\label{Prop:monodromy1}
    Let $(M,\lbrace\cdot,\cdot\rbrace)$ be a Poisson manifold whose first jet algebroid has constant rank anchor $\pi^\sharp:J^1M\to TM$, and let $(S,\omega_S)$ be the symplectic leaf through $p\in M$. Then, the isotropy Lie algebras assemble in a vector bundle $\ker(\pi^\sharp)\cong\underline{\Rr}_M\oplus\nu^*(\Img(\pi^\sharp))$ and 
    $$\mathcal{N}_p(J^1M) = \lbrace (A_{\omega_S}(\sigma),A'_{\omega_S}(\sigma))\mid\sigma\in\pi_2(S,p)\rbrace.$$
\end{prop}
\paragraph{The non-integrable example revisited ---} Let $S^5=\Ss(\sso(4)^*)$ as above. We computed the monodromy groups of the cotangent algebroid $T^*S^5$ and saw they were not necessarily discrete. Computing now the first jet of the symplectic area function~\eqref{Eq:sympAreaSo4} yields
\begin{align*}
    j^1A_{\omega_\theta}(m,n) & =\big(A_{\omega_\theta}(m,n),dA_{\omega_\theta}(m,n)\big) \\
        & =\big(2\pi(mr+ns),2\pi(nr-ms)d\theta\big)=2\pi\begin{pmatrix}
            r & s \\
            -sd\theta & rd\theta
        \end{pmatrix}\begin{pmatrix}
            m \\
            n
        \end{pmatrix}.
\end{align*}
Since $r=\cos\theta$ and $s=\sin\theta$, $\begin{pmatrix}
            r & s \\
            -sd\theta& rd\theta
        \end{pmatrix}$ is a rotation in $\Rr\oplus\Rr d\theta$; and, in particular, its image $\mathcal{N}_{(x,y)}(J^1S^5)$ is always a rotated copy of the standard lattice $2\pi\Zz\oplus2\pi\Zz d\theta$, hence discrete for every $(x,y)\in S^5$. One cannot immediately conclude that $J^1S^5$ is integrable because, firstly, we have not computed the monodromies of $J^1S^5$ at $(x,0),(0,y)\in S^5$, and secondly, we have not evaluated the transversal obstruction. 
It is known, however (see, e.g.~\cite{Nos:2021}), that the linear Poisson structure on the dual of a Lie algebra $\gg$ restricts to a Jacobi structure on $\Ss(\gg^*)$ whose first jet bundle always integrates explicitly to the cosphere bundle $\Ss(T^*G)$ on any Lie group $G$ integrating $\gg$. In particular, $J^1S^5$ integrates to the full subgroupoid $\Ss(T^*\Spin(4))$ of the cotangent groupoid, which, again, after trivialization, can be seen as the subgroupoid of an action groupoid of the type~\eqref{Eq:cotGpd} 
\begin{equation}\label{Eq:CosphereBdl}
    \xymatrix{\Spin(4)\ltimes S^5 \ar@<-0.5ex>[r]\ar@<0.5ex>[r] & S^5.}
\end{equation}
That the action of $\Spin(4)$ restricts to the sphere follows in fact from our $\langle\cdot,\cdot\rangle$ being $\Ad$-invariant. Using this presentation, one implicitly sees the shape of the monodromies at the subregular strata; indeed, because the stabilizer of $(x,0)\in S^5$ is isomorphic to a copy of $S^1\times\Sp(1)$ inside $\Spin(4)=\Sp(1)\times\Sp(1)$, so $\mathcal{N}_{(x,0)}(J^1S^5)$ is necessarily isomorphic to a copy of $\Zz\times\lbrace0\rbrace$ inside the isotropy Lie algebra $\gg_{(x,0)}(J^1S^5)=\Rr\oplus\ssp(1)$, and similarly, $\mathcal{N}_{(0,y)}(J^1S^5)\cong\lbrace 0\rbrace\times\Zz\subset\ssp(1)\oplus\Rr=\gg_{(0,y)}(J^1S^5)$. The stabilizer at $(x,y)\in S^2_r\times S^2_s\subset S^5$ for $rs>0$ of the adjoint action of $\Spin(4)$ on $\sso(4)$ is in fact the 2-torus $q_x^{-1}(x)\times q_y^{-1}(y)$ which is isomorphic to $(\Rr\oplus\Rr d\theta)/\mathcal{N}_{(x,y)}(J^1S^5)$.

${}$

\noindent The key difference between the integrating groupoids~\eqref{Eq:cotGpd} and~\eqref{Eq:CosphereBdl} is that the former carries a \textbf{multiplicative symplectic structure}, whereas the latter carries a \textbf{multiplicative contact structure}; here, the former is the canonical symplectic form on the cotangent bundle, and the latter is the kernel of the restriction of the \textbf{tautological Liouville $1$-form} to the cosphere bundle. 

\noindent In contact geometry, whenever the structure is given by the kernel of a contact form $\alpha\in\Omega^1(M)$, there is a unique \textbf{Reeb vector field} $R^\alpha\in\XX(M)$ determined by the equations
\begin{align}\label{Eq:ReebEq}
    d\alpha(R^\alpha,\cdot) & \equiv 0, & \langle\alpha\vert R^\alpha\rangle & =1.
\end{align}

\paragraph{The contact geometry of $\Ss(T^*\Spin(4))$ ---} Under left trivialization, the induced contact structure on~\eqref{Eq:CosphereBdl}, $\lambda\in\Omega^1(\Spin(4)\times S^5)$ is given by
$$\lambda_{(g,h;x,y)}=\langle x,g^{-1}dg\rangle+\langle y,h^{-1}dh\rangle,\quad\textnormal{for }(g,h;x,y)\in\Spin(4)\times S^5. $$
Here, by a slight abuse of notation we write $\langle\cdot,\cdot\rangle$ for the real part of the pairing $q_0^*q_1$. In this presentation, $\lambda$ is easily seen to define a \textbf{multiplicative $1$-form}; indeed, the invariance of the pairing implies that $m^*\lambda=\textnormal{pr}_1^*\lambda+\textnormal{pr}_2^*\lambda$ on the space of composable arrows $(\Spin(4)\times S^5)\times_{S^5}(\Spin(4)\times S^5)$. 
The Reeb vector field $R^\lambda\in\XX(\Spin(4)\times S^5)$ of the multiplicative contact form $\lambda$ is \textbf{left-invariant}; in symbols, for $(g,h;x,y)\in\Spin(4)\times S^5$, 
\begin{equation}\label{Eq:multReeb}
    R^\lambda_{(g,h;x,y)}=(d_1\texttt{L}_gx,d_1\texttt{L}_hy;0,0)\in T_{(g,h)}\Spin(4)\oplus T_{(x,y)}S^5.
\end{equation}
$R^\lambda$ is also \textbf{complete}, as its flow is computed to be
$$\Phi^\tau_{R^\lambda}(g,h;x,y)=(ge^{\tau x},he^{\tau y};x,y),$$
which is defined for all $\tau\in\Rr$. 
Since $e^{\tau x}\in\Rr\oplus\Rr x$ for all $x\in\ssp(1)$, it follows from the flow formula that the Reeb vector field $R^\lambda$ is tangent to both the source and target fibres as the source and target remain constant for all values of $\tau\in\Rr$ (cf.~\cite[Lemma 1.23.]{Nos:2021}). In particular, if $(x,y)\in S^2_r\times S^2_s\subset S^5$ for $rs>0$, and $(r_0,s_0)\in\Rr^2$, the arrow $\big(\cos(r_0)+\frac{x}{r}\sin(r_0),\cos(s_0)+\frac{y}{s}\sin(s_0);x,y\big)\in\Spin(4)\times S^5$ belongs to the isotropy 2-torus $q_x^{-1}(x)\times q_y^{-1}(y)\times\lbrace(x,y)\rbrace$ and its flow in $\Spin(4)\times S^5$ acts linearly tracing the Reeb orbit
$$\Big\lbrace\big(\cos(r_0+\tau r)+\frac{x}{r}\sin(r_0+\tau r),\cos(s_0+\tau s)+\frac{y}{s}\sin(s_0+\tau s);x,y\big)\mid\tau\in\Rr\Big\rbrace.$$
In particular, these Reeb orbits are periodic if and only if $s/r\in\Qq$, and dense otherwise. Recall now that $\mathcal{N}_{(x,y)}(T^*S^5)$ is discrete, also, if and only if $s/r\in\Qq$; moreover, the map $(a,b)\longmapsto (sa-rb)d\theta$ defines an isomorphism
\begin{equation}\label{Eq:isotropies}
    \frac{\Rr^2}{2\pi\Zz^2+\Rr(r,s)}\cong\frac{\Rr d\theta}{2\pi(s\mathbb Z+r\mathbb Z)\d\theta}\cong\frac{\gg_{(x,y)}(T^*S^5)}{\mathcal{N}_{(x,y)}(T^*S^5)}.
\end{equation}


\section{The Weinstein groupoid of $T^*S^5$}\label{sec:main}
Given a Lie algebroid $A$ over $M$, define the Banach space $\P(A)$ of $A$-paths as consisting of $C^1$ Lie algebroid maps $TI\longrightarrow A$ covering $C^2$ curves. $\P(A)$ comes endowed with a (finite codimensional) foliation by $A$-homotopy classes --- where two $A$-paths are $A$-homotopic if and only if there is a Lie algebroid map $TI^2\longrightarrow A$ with the appropriate boundary conditions. The topological space $\G(A)$ of $A$-paths modulo $A$-homotopy carries the structure of a topological groupoid over $M$ that is referred to as the \textbf{Weinstein groupoid of} $A$. The obstruction of Theorem~\ref{Theo:CF} is an obstruction for $\G(A)$ to be smooth; in case it is, the foliation of $\P(A)$ by $A$-homotopy classes is \textbf{simple}, i.e., $A$-homotopy classes are fibres of a submersion $\P(A)\longrightarrow\G(A)$.
 
\noindent Letting $S^5=\Ss(\sso(4)^*)$ as above, the isomorphism~\eqref{Eq:isotropies} suggests one may realize $\G(T^*S^5)$ as a finite dimensional quotient: \emph{The leaf space of $\Spin(4)\ltimes S^5$ foliated by Reeb orbits} (see Theorem~\ref{Theo:main}). In fact,~\cite{Androulidakis} gives another clue: A Lie algebroid $A$ over $M$ is called \textbf{transitive} if its anchor map is surjective. As a consequence, the anchor distribution integrates to the trivial foliation with a single leaf $M$ and, due to Theorem~\ref{Theo:CF}, only the longitudinal obstruction for $A$ survives: If $A$ is not integrable, it is because the monodromy group at any point is not discrete in the (center of the) isotropy Lie algebra. The following result states that, under certain topological assumptions, one can construct an \textbf{Almeida--Molino integrable lift of} $A$, enlarging the isotropy Lie algebra so that the monodromy groups may become discrete. 
\begin{theorem}[Theorem 2.4. in~\cite{Androulidakis}]\label{Theo:Androulidakis}
    Let $M$ be a simply-connected manifold such that $\pi_2(M)$ has finite rank $r\geq2$. Let $A\to TM$ be a transitive Lie algebroid with abelian isotropy, isomorphic to $\underline{\Rr^\ell}_M\times_\omega TM$ for some closed $\omega\in\Omega^2(M,\Rr^\ell)$. Then, there exists an extension of Lie algebroids
    \begin{equation}\label{Eq:Almeida-Molino}
        \xymatrix{
            (0)\ar[r] & K \ar[r] & B_{\overline{\omega}} \ar[r]^{q} & A \ar[r] & (0),
        }
    \end{equation}
where $B_{\overline{\omega}}$ is transitive, integrable and isomorphic to $\underline{\Rr^{\texttt{n}(A)\times\ell}}_M\times_{\overline{\omega}}TM$ for some closed $\overline{\omega}\in\Omega^2(M,\Rr^{\texttt{n}(A)\times\ell})$, where $\texttt{n}(A)\leq r$ is the rank of the monodromy $\mathcal{N}_p(A)$ at some (any) $p\in M$.
\end{theorem}

\noindent Note that the restriction of the cotangent algebroid $T^*S^5$ to an orbit $S=S^2_r\times S^2_s$ yields a transitive Lie algebroid that is isomorphic to $\underline{\Rr}_S\times_{\omega_{(r,s)}}TS$, where $\omega_{(r,s)}:=\textnormal{pr}_1^*\omega_r-(r/s)\textnormal{pr}_2^*\omega_s$. Since $S^2_r\times S^2_s$ is simply connected with finite-rank $\pi_2$, one may make the construction of Theorem~\ref{Theo:Androulidakis} to yield an Almeida--Molino integrable lift isomorphic to the restriction of the first jet algebroid $J^1S^5$ to $S$ together with an explicit map $q:J^1_SS^5\longrightarrow T^*_SS^5$ fitting in the restriction of \eqref{Eq:jetSqce} to $S$ (cf.~\cite[Example 2.7.]{Androulidakis}). 
\begin{remark}\label{Rmk:Almeida-Molino}
    The restriction of $T^*S^5$ to the subregular leaves is integrable, as well as the restriction to leaves with discrete monodromy; however, there is no open neighbourhood of these leaves where $T^*S^5$ is integrable, as any such neighbourhood must contain a leaf whose monodromy is not discrete. Thus, one may interpret the first jet algebroid $J^1S^5$ as an \textbf{integrable lift} for the \emph{non-transitive} (in fact, non-regular) $T^*S^5$. The construction of Theorem~\ref{Theo:Androulidakis} depends on the choice of a \textbf{system of generators} for the finite-rank $\pi_2$. The wording of the previous paragraph can be reversed to say that, when $\kappa\in\Rr\setminus\Qq$, \emph{the first jet algebroid of $S^5$ provides a canonical Almeida-Molino integrable lift for the transitive Lie algebroid} $\underline{\Rr}_{S^2\times S^2}\times_{\omega_\kappa}T(S^2\times S^2)$, where $\omega_\kappa=\textnormal{pr}_1^*\omega_0+\kappa\textnormal{pr}_2^*\omega_0$. 
\end{remark}

\noindent Since $J^1S^5$ integrates to the groupoid $\Ss(T^*\Spin(4))$ of~\eqref{Eq:CosphereBdl}, the Weinstein groupoid $\G(J^1_SS^5)$ is smooth and equal to the restriction $\Spin(4)\ltimes S\rightrightarrows S$. In agreement with \cite{tri} and \cite{PreQCrainic}, the isotropy groups of $\G(J^1_SS^5)$ are 2-tori given by the quotient of $\Rr^2$ modulo the (discrete) group of periods $Per(\omega_r)\oplus (-r/s)Per(\omega_s)$; therefore, $\G(J^1_SS^5)$ corresponds to the \textbf{gauge groupoid} of a principal torus bundle. If $r/s\in\Rr\setminus\Qq$, taking the Weinstein groupoids of the Almeida--Molino extension~\eqref{Eq:Almeida-Molino}, one obtains the following short exact sequence of topological groupoids:
\begin{equation}\label{Eq:WeinsSeq}
        \xymatrix{
            1 \ar[r] & S\times\Rr \ar[r]^{\iota_S\quad} & \G(J^1_SS^5) \ar[r]^{q} & \G(T^*_SS^5) \ar[r] & 1,
        }
    \end{equation}
where $S\times\Rr\rightrightarrows S$ is a bundle of Lie groups and $\iota_S(x,y;\tau)=(e^{\tau x},e^{\tau y};x,y)\in\Spin(4)\times S$. The transitive topological groupoid $\G(T^*_SS^5)$ is thus the quotient $\G(J^1_SS^5)/\iota_S(S\times\Rr)$, and the isotropy groups are related by~\eqref{Eq:isotropies} with the leaf space of the foliation by Reeb orbits. If on the other hand, $r/s\in\Qq$, there is an induced sequence~\eqref{Eq:WeinsSeq}, though not exact at $S\times\Rr$. This can be combined with~\cite[Theorem 2.]{crainic_zhu} to conclude globally: 

\begin{theorem}\label{Theo:main}
    Let $S^5$ be the Poisson cosphere $\Ss(\sso(4)^*)$. Then, the space of arrows of the Weinstein groupoid $\G(T^*S^5)$ is the leaf space of the foliation by Reeb orbits of $\mathbb{S}(T^*\Spin(4))$.
\end{theorem}
\begin{proof}
The projection $q:J^1S^5\to T^*S^5$ induces a continuous morphism at the level of paths $\P q:\P(J^1S^5)\to\P(T^*S^5)$. By choosing a smooth splitting of~\eqref{Eq:jetSqce}, every \emph{cotangent path} admits a lift, thus implying surjectivity for $\P q$. If $ad\tau+bd\epsilon:TI^2\to T^*S^5$ is a \emph{cotangent homotopy}, one can use the same splitting to lift it to a $J^1S^5$-homotopy with prescribed initial lifted path; indeed, at the level of paths, there is an extension cocycle $c$ that takes values in the \emph{central} component and this is bound to satisfy a scalar equation of the form $\partial_\tau v-\partial_\epsilon u=\pm c(a,b)$. One chooses $v=0$ and integrates in $\epsilon$ for $u$, with its prescribed initial value. The boundary condition $b=0$ at the path endpoints is preserved. In particular, a lift of a null-homotopic $T^*S^5$-path is homotopic to a path in $\ker(q)$, whose integrated arrow is $(e^{\tau x},e^{\tau y};x,y)$ for some $\tau\in\Rr$. Conversely, every such arrow projects to the unit. This identifies the fibres of the induced morphism with the Reeb orbits. Lastly, since $\P q$ admits a continuous right inverse, it descends to a quotient map $\G(J^1S^5)\to\G(T^*S^5)$ (using the usual compatible path regularity conventions).
\end{proof}


\section{Non-integrability and Lie 2-groupoids}\label{sec:3}
Given a Lie algebroid $A$ over $M$, if the Weinstein groupoid $\G(A)$ is smooth, it is described by a transversal to the foliation of $\P(A)$ by $A$-homotopy classes. In~\cite{StackyInt,PoissonZhu}, it is explained how, whenever this foliation is not simple, the \textbf{holonomy stack} of the foliation is presented by an \textbf{\'etale} Lie groupoid that serves as a substitute for the transversal. Consequently, although $A$ may not be integrable by a Lie groupoid, there is always a \textbf{stacky Lie groupoid} that plays the r\^{o}le of its integration. Moreover, using~\cite{zhu}, there is a \textbf{Lie 2-groupoid} whose Lie 2-algebroid is $(0)\to A\to TM$ (see~\cite{CabreraDelHoyo2026}). In this section, we assume this \emph{higher} perspective: Instead of thinking of the exact sequence~\eqref{Eq:jetSqce} as an extension, we think of $\underline{\Rr}_M\to J^1M\overset{\pi^\sharp}{\to} TM$ as a Lie 2-algebroid \emph{homologically equivalent} to $(0)\to T^*M\overset{\pi^\sharp}{\to} TM$. 
For $S^5=\Ss(\sso(4)^*)$, we interpret Theorem~\ref{Theo:main} as saying that the extra dimension in the isotropy of $J^1S^5$ integrates to the orbits of the Reeb vector field, thus providing a finite-dimensional model out of which we will read an \emph{integrating Lie 2-groupoid} for $T^*S^5$.

\subsection{The strict Lie $2$-groupoid integrating $\underline{\Rr}_{S^5}\to J^1S^5$}\label{ssec:Duskin}
Let $K$ be the bundle of Lie groups $S^5\times\Rr\rightrightarrows S^5$. The groupoid $\Spin(4)\ltimes S^5$ in~\eqref{Eq:CosphereBdl} acts on $K$ by transport by
$$(g,h;x,y)\cdot (x,y;\tau)=(\Ad_g x,\Ad_h y;\tau)$$
for $(g,h;x,y)\in\Spin(4)\ltimes S^5$ and $(x,y;\tau)\in S^5\times\Rr$. Integrating the inclusion of the kernel of $q:J^1S^5\longrightarrow T^*S^5$ yields 
$$\xymatrix{\iota_K:K \ar[r] & \Spin(4)\ltimes S^5:(x,y;\tau) \ar@{|->}[r] & (e^{\tau x},e^{\tau y};x,y)}$$
Because the exponential map is equivariant, so is the inclusion $\iota_K$. $\iota_K$ also verifies the \textbf{Peiffer identity} $\iota_K(x,y;\tau)\cdot (x,y;\tau')=(x,y;\tau+\tau'-\tau)$, because $K$ is a bundle of abelian Lie groups and $\iota_K(x,y;\tau)$ lies in the isotropy of $\Spin(4)\ltimes S^5$ at $(x,y)\in S^5$. Thus, $\iota_K:K\to\Spin(4)\ltimes S^5$ is a \textbf{crossed module of Lie groupoids} in the sense of Definition 3.3. in \cite{MackCross} (cf.~\cite{AZ}).

\noindent The crossed module of Lie groupoids $\iota_K:K\to\Spin(4)\ltimes S^5$ determines a 2-category (see, e.g.~\cite{Cai2022}) whose space of objects is $S^5$, whose space of 1-morphisms is $\Spin(4)\times S^5$, and whose space of 2-morphisms has a map $(g,h;x,y)\Longrightarrow (g,h;x,y)\iota_K(x,y;\tau)=\Phi^\tau_{R^\lambda}(g,h;x,y)$ for each $\tau\in\Rr$. In other words, 2-morphisms relate 1-morphisms that lie on the same Reeb orbit with one another. Vertical composition is given by addition, as $\Phi^{\tau_0}_{R^\lambda}\circ\Phi^{\tau_1}_{R^\lambda}=\Phi^{\tau_0+\tau_1}_{R^\lambda}$; whereas, horizontal composition is given by
$$\Phi^{\tau_2}_{R^\lambda}(g',h';\Ad_gx,\Ad_hy)\Phi^{\tau_1}_{R^\lambda}(g,h;x,y)=\Phi^{\tau_1+\tau_2}_{R^\lambda}(g'g,h'h;x,y).$$
If $\tau=0$, $\Phi^0_{R^\lambda}(g,h;x,y)$ is the identity $2$-arrow. Every $2$-morphism $\Phi^\tau_{R^\lambda}(g,h;x,y)$ is invertible with inverse $\Phi^{-\tau}_{R^\lambda}(g,h;x,y)$. The left and right invariance of the Reeb vector field imply that the flow verifies the following equations (cf. Eq.~\eqref{Eq:multReeb}): 
\begin{align}\label{eq:flow}
    \Phi_{R^\lambda}^\tau(g'g,h'h;x,y) & =\Phi_{R^\lambda}^\tau(g',h';\Ad_gx,\Ad_hy)(g,h;x,y) \\\nonumber
     & =(g',h';\Ad_gx,\Ad_hy)\Phi_{R^\lambda}^\tau(g,h;x,y).
\end{align}

\noindent Associated to a 2-category, there is a simplicial set $\mathcal{D}_\bullet$ given by its \textbf{Duskin nerve} (see, e.g.~\cite{Street1987,Duskin2002}). The spaces of 0- and 1-simplices are given again by $\mathcal{D}_0=S^5$ and $\mathcal{D}_1=\Spin(4)\times S^5$, respectively. The space of 2-simplices is given by $\mathcal{D}_2=\Rr\times\Spin(4)^2\times S^5$, where a 2-simplex $(\tau;g_0,h_0,g_1,h_1;x,y)\in \mathcal{D}_2$ is schematically given by 
\begin{equation*}
    \xymatrix{
            & \overset{(\Ad_{g_1}x,\Ad_{h_1}y)}{\bullet} \ar[dl]_{(g_0,h_0;\Ad_{g_1}x,\Ad_{h_1}y)\quad} & \\
    \underset{(\Ad_{g_0g_1}x,\Ad_{h_0h_1}y)}{\bullet} &         & \underset{(x,y)}{\bullet} \ar[ul]_{(g_1,h_1;x,y)}\ar[ll]^{\qquad(g_0g_1e^{-\tau x},h_0h_1e^{-\tau y};x,y)}
    }
\end{equation*}
As it turns out, the Duskin nerve of the 2-category associated to a crossed module of Lie groupoids is \textbf{$3$-coskeletal} \cite{Yudin2011}; hence, these formulas define a Lie 2-groupoid. The 1-horn maps are the source and target submersions. A 2-horn consists of two edges, and for each choice $\tau\in\Rr$, the missing edge is obtained by multiplication, inversion and a $\tau$-flow along the Reeb orbit. This identifies each 2-horn projection $\mathcal{D}_2\longrightarrow\Lambda^2_n(\mathcal{D}_\bullet)$ with a trivial real-line bundle for all $n\in\lbrace0,1,2\rbrace$. For a 3-horn all edges and three triangles are known, and the tetrahedral equality solves uniquely for the remaining triangle parameter. Its edge compatibility follows from the given triangles by equivariance and cancellation. Hence, for $m\geq 3$, $\mathcal{D}_m=\Rr^{\binom m2}\times\Spin(4)^m\times S^5$, and the whole structure is determined by the face maps $\partial_n:\mathcal{D}_3\to \mathcal{D}_2$. Explicitly, if $\vec{\tau}=(\tau_0,\tau_1,\tau_2)\in\Rr^{\binom 32}$, $(\mathbf{g,h})=(g_0,h_0,g_1,h_1,g_2,h_2)\in\Spin(4)^3$ and $(x,y)\in S^5$, $\partial_n (\vec{\tau};\mathbf{g,h};x,y)$ is given by
\begin{align}\label{faceMaps}
\resizebox{0.9\textwidth}{!}{$\displaystyle
\begin{cases}
(\tau_0;g_1,h_1,g_2,h_2;x,y) & \textnormal{if }n=0 \\
(\tau_1;g_0,h_0,g_2,h_2;x,y) & \textnormal{if }n=1 \\
(\tau_2;g_0\Ad_{g_2}e^{\tau_3x}g_1^*,h_0\Ad_{h_2}e^{\tau_3y}h_1^*,g_1g_2e^{-\tau_0x},h_1h_2e^{-\tau_0y};x,y) & \textnormal{if }n=2 \\
(\tau_3;g_0\Ad_{g_2}e^{\tau_3x}g_1^*,h_0\Ad_{h_2}e^{\tau_3y}h_1^*,g_1,h_1;\Ad_{g_2}x,\Ad_{h_2}y) & \textnormal{if }n=3 
\end{cases}
$}
\end{align} 
where $\tau_3:=\tau_0-\tau_1+\tau_2$.

\subsection{Holonomy and monodromy of the Reeb foliation}\label{ssec:Reeb} 
In subsection~\ref{ssec:Duskin}, we constructed a Lie 2-groupoid $\mathcal{D}_\bullet$ out of the crossed module of Lie groupoids integrating the Lie 2-algebroid $\underline{\Rr}_{S^5}\to J^1S^5$. Because the latter is quasi-isomorphic to the cotangent algebroid $T^*S^5$, we expect $\mathcal{D}_\bullet$ to be \textbf{Morita equivalent} to a Lie 2-groupoid that plays the r\^ole of an \emph{integration}. Following \cite[Theorem 4.2.]{zhu}, there is a stacky Lie groupoid associated to $\mathcal{D}_\bullet$ whose space of arrows is the quotient stack of the \textbf{bigon groupoid} $\partial_0^{-1}(\sigma_0(S^5))=\lbrace(\tau;g_0,h_0,g_1,h_1;x,y)\in \mathcal{D}_2\mid (g_1,h_1)=(1,1)\in\Spin(4)\rbrace$. It is straightforward to check that this groupoid is isomorphic to $\Rr\ltimes(\Spin(4)\times S^5)\rightrightarrows\Spin(4)\times S^5$. This turns out to be isomorphic to the monodromy and the holonomy groupoids of the Reeb foliation on $\Ss(T^*\Spin(4))$, as the following result ensues.
\begin{prop}\label{Prop:ReebGpd}
Let $\R$ be the foliation by the orbits of the Reeb vector field $R^\lambda\in\XX(\Ss(T^*\Spin(4)))$ associated with the contact manifold $(\Ss(T^*\Spin(4)),\lambda)$. Then, the monodromy and the holonomy groupoids of $\R$ both coincide with the flow action groupoid $\Rr\ltimes(\Spin(4)\times S^5)\rightrightarrows\Spin(4)\times S^5$.
\end{prop}
\begin{proof}
A nowhere-vanishing complete vector field parametrizes the universal cover of each orbit of $R^\lambda$, so the action groupoid is the monodromy groupoid. To show that the quotient to holonomy is injective, it suffices to show that every nonzero period has nontrivial holonomy.

\noindent At a regular point $(x,y)\in S^5$, set $x=u\cos\theta$, $y=v\sin\theta$ with $u,v\in\Ss(\Im(\Hh))$. If $T$ is a nonzero period, differentiation of the time-$T$ map along the $\theta$ direction produces, in addition to the original variation of $(x,y)$, an angular displacement $T(-\sin\theta,\cos\theta)$ in the torus. This is nonzero modulo the Reeb direction $(\cos\theta,\sin\theta)$; therefore, the induced map on the normal bundle is not the identity. The normal derivative of a return map represents the linear holonomy, since corrections to return time are tangent to the orbit. At $(x,0),(0,y)\in S^5$, any variation depends on the entry where the zero is; thus, the holonomy representation of each periodic orbit is faithful.
\end{proof}
\noindent It follows from Proposition~\ref{Prop:ReebGpd} that, at the level of stacks
$$(\Spin(4)\times S^5)//\Rr\simeq \Ss(T^*\Spin(4))//\operatorname{Mon}(\R)\simeq \Ss(T^*\Spin(4))//\operatorname{Hol}(\R),$$
any of which present the stack of arrows of the stacky Lie groupoid of $\mathcal{D}_\bullet$. To pass to an \'etale presentation, one needs to restrict these foliation groupoids to a transverse. In general, one must do some work to recover the multiplicative structure (that determines the restricted space of 2-simplices by~\cite[Theorem 4.1.]{zhu}); however, because we already checked that the groupoid of bigons of $\mathcal{D}_\bullet$ coincides with the foliation groupoids, we only need to restrict the Duskin nerve to a transversal.

\subsection{An explicit complete transversal}\label{ssec:Trans}
In this section, we consider an explicit complete transversal to the Reeb foliation on $(\Ss(T^*\Spin(4)),\lambda)$ to produce an \'etale presentation of the Lie 2-groupoid $\mathcal{D}_\bullet$ of Subsection~\ref{ssec:Duskin}. Given a contact manifold $(M,\alpha)$, Eq.'s~\eqref{Eq:ReebEq} ensure that the Reeb vector field $R^\alpha\in\XX(M)$ is transverse to the contact distribution $\ker(\alpha)$. A transversal to the Reeb foliation, however, need not be tangent to the contact distribution; it need only be complementary to the Reeb line. Every regular foliation admits a complete transversal, and compactness of $\Spin(4)\times S^5$ allows a finite family of local transverse disks. We propose a construction using global quaternionic slices instead. 

\noindent We begin this section tempering our expectations for the type of transversals one may construct. Indeed, should $\Spin(4)\times S^5$ admit a complete compact global cross-section $T$, then $\Spin(4)\times S^5$ would be a mapping torus for the \textbf{first return map} (see, e.g. \cite{Hirsch,Katok}). This is impossible since the fundamental group of every mapping torus surjects onto $\Zz$, whereas $\Spin(4)\times S^5$ is a product of spheres and, thus, simply-connected. Besides this topological obstruction, there is a further restriction stemming from the contact geometry. 
\begin{prop}\label{Prop:contact}
Let $(M,\alpha)$ be a contact manifold. The foliation by orbits of the Reeb vector field $R^\alpha\in\XX(M)$ admits no nonempty codimension 1 compact immersed transversal without boundary if $\dim(M)\geq 3$.
\end{prop}
\begin{proof}
Assume by contradiction that there exists such an immersed transversal $\iota:T\longrightarrow M$. It follows from Eq.~\eqref{Eq:ReebEq} and from the non-degeneracy of the contact form that $\ker(d\alpha)=\Rr R^\alpha$. Therefore, the form $\omega_T=\iota^*d\alpha$ is non-degenerate; moreover, it is exact, with primitive $\iota^*\alpha$. Let now $\dim(M)=2n+1$ and consider the orientation form $\omega_T^n\in\Omega^{2n}(T)$. The contradiction follows from Stokes' theorem, as 
$$0<\int_T\omega_T^n=\int_T d(\iota^*\alpha\wedge\omega_T^{n-1})=0.$$
\end{proof}


\noindent Recall that $\Spin(4)=\Sp(1)\times\Sp(1)$ and that $S^5\subset \ssp(1)\oplus\ssp(1)$. To emphasize the symmetry of our construction, we deviate slightly from our notation convention and write the arrows of the contact groupoid~\eqref{Eq:CosphereBdl} as $\gamma=(g_+,g_-;x_+,x_-)\in\Spin(4)\times S^5$, with source
$s(\gamma)=(x_+,x_-)$, target $t(\gamma)=(\Ad_{g_+} x_+,\Ad_{g_-} x_-)$, and Reeb flow $\Phi^\tau_{R^\lambda}(\gamma)=(g_+e^{\tau x_+},g_-e^{\tau x_-};x_+,x_-)$. 
For each imaginary generator $a\in\lbrace i,j,k\rbrace$, define the two connected components  
\begin{align*}
\mathcal{T}_a^\pm &:=\lbrace\gamma\in\Spin(4)\times S^5\mid\langle a,g_\pm\rangle=0,\ \langle a,g_\pm x_\pm\rangle>0\rbrace.
\end{align*}
Further, let
$$\mathcal{T}_0:=\lbrace(e^{\xi_+},e^{\xi_-};x_+,x_-)\in\Spin(4)\times S^5\mid \langle\xi_+,x_+\rangle+\langle\xi_-,x_-\rangle=0,\vert\xi_\pm\vert<\tfrac{\pi}{2}\rbrace,$$
and set $\mathcal{T}:=\mathcal{T}_0\sqcup\bigsqcup_{a\in\lbrace i,j,k\rbrace} (\mathcal{T}_a^+\sqcup\mathcal{T}_a^-)$ and $\iota_\mathcal{T}:\mathcal{T}\to\Spin(4)\times S^5$ to be given by the inclusions. For the purpose of the next Proposition, we regard the cosphere bundle $\Ss(T^*\Spin(4))$ as trivialized and isomorphic to $\Spin(4)\times S^5$.
\begin{prop}\label{Prop:Transversal}
Let $\R$ be the foliation by the orbits of the Reeb vector field $R^\lambda\in\XX(\Ss(T^*\Spin(4)))$ associated with the contact manifold $(\Ss(T^*\Spin(4)),\lambda)$.
The immersion $\iota_\mathcal{T}$ defines a complete transversal to $\R$ with exactly seven ten-dimensional connected components. Moreover, $u:S^5\to \mathcal{T}$ given by $u(x_+,x_-)= (1,1;x_+,x_-)\in \mathcal{T}_0$ defines a global unit section, and both $s\circ\iota_\mathcal{T},\,t\circ\iota_\mathcal{T}:\mathcal{T}\to S^5$ are surjective submersions.
\end{prop}
\begin{proof}
\emph{The sheet $\mathcal{T}_0$.} $\mathcal{T}_0$ is an open disc bundle inside $TS^5$; hence, the restriction of the exponential map realizes it as an embedded connected submanifold of $\Spin(4)\times S^5$. A tangent vector of the form $(X,0)\in T_\gamma \mathcal{T}_0\leq T_{(e^{\xi_+},e^{\xi_-})}\Spin(4)\oplus T_{(x_+,x_-)}S^5$ has left-trivialized components $(D_{\xi_+}X_+,D_{\xi_-}X_-)$, where $D_\xi=(1-e^{-\mathrm{ad}_\xi})/\mathrm{ad}_\xi$ and $(X_+,X_-)\perp(x_+,x_-)$. Since the Reeb vector field has components $(x_+,x_-)$, it is tangent to $\mathcal{T}_0$ only when $\langle D_{\xi_+}^{-1}x_+,x_+\rangle+\langle D_{\xi_-}^{-1}x_-,x_-\rangle=0$. Decomposing each $x_\pm=x_\pm^\parallel+x_\pm^\perp$ with respect to $\xi_\pm$, one computes 
$$\langle D_{\xi_\pm}^{-1}x_\pm,x_\pm\rangle=|x_\pm^\parallel|^2+|\xi_\pm|\cot|\xi_\pm|\,|x_\pm^\perp|^2, $$
which is positive for $x_\pm\neq0$ and $|\xi_\pm|<\pi/2$. Since $|x_+|^2+|x_-|^2=1$, the sum is always positive.

\noindent\emph{The sheets $\mathcal{T}_a^\pm$.} Transversality at $\gamma\in\mathcal{T}_a^\pm$ follows immediately from the defining relation $d_\gamma\langle a,g_\pm\rangle(R^\lambda)=\langle a,g_\pm x_\pm\rangle>0$.
For completeness let $\gamma\in\Spin(4)\times S^5$ with $r_\pm=|x_\pm|>0$. The quaternions $g_\pm$ and $g_\pm x_\pm/r_\pm$ span a plane, which cannot lie in the line
orthogonal to $\Im(\Hh)$. Hence, for some $a\in\lbrace i,j,k\rbrace$, the function
$$\tau\mapsto\langle a,g_\pm e^{\tau x_\pm}\rangle=\langle a,g_\pm\rangle\cos (r_\pm\tau)+\tfrac{1}{r_\pm}\langle a,g_\pm x_\pm\rangle\sin (r_\pm\tau) $$
is a nonzero sinusoid, with a zero of positive derivative. If one of $x_\pm$ vanishes, then $x_\mp\neq0$ and the argument ensues.

\noindent Observe that for each $a\in\lbrace i,j,k\rbrace$, the endomorphism $g\mapsto g^*a$ maps $\lbrace g\in\Sp(1):\langle a,g\rangle=0\rbrace$
diffeomorphically onto $\Ss(\Im(\Hh))$. So, topologically, $\mathcal{T}_a^+$ is a bundle of open hemispheres isomorphic to $\textnormal{pr}_1^*TS^2\oplus\underline{\Rr^3}_{S^2\times S^3}$. Since $TS^2\oplus\underline{\Rr}_{S^2}$ is trivial, $\mathcal{T}_a^+\cong\underline{\Rr^5}_{S^2\times S^3}$, and likewise $\mathcal{T}_a^-\cong\underline{\Rr^5}_{S^3\times S^2}$.

\noindent\emph{Source and target.} As we remarked, $R^\lambda$ is tangent to both source and target fibres, now since $T(\Spin(4)\times S^5)=d\iota_{\mathcal{T}}(T\mathcal{T})\oplus\Rr R^\lambda$, $d(s\circ\iota_{\mathcal{T}})$ and $d(t\circ\iota_{\mathcal{T}})$ are surjective. Surjectivity follows from $s\circ\iota_{\mathcal{T}}\circ u=t\circ\iota_{\mathcal{T}}\circ u=\mathrm{id}_{S^5}$.
\end{proof}

\noindent Given a transversal $\mathcal{T}$ like that of Proposition~\ref{Prop:Transversal}, one can restrict the foliation groupoid $\operatorname{Mon}(\R)=\operatorname{Hol}(\R)\rightrightarrows \Ss(T^*\Spin(4))$ to produce an induced \textbf{\'etale presentation}:
\begin{equation}\label{Eq:HolGpd}
    \xymatrix{\H_\mathcal{T}=\lbrace(p,\tau,q)\in \mathcal{T}\times\Rr\times \mathcal{T}\mid\Phi^\tau_{R^\lambda}(\iota_\mathcal{T}(p))=\iota_\mathcal{T}(q)\rbrace \ar@<-0.5ex>[r]\ar@<0.5ex>[r] & \mathcal{T}.}
\end{equation}
Transversality implies that both source and target maps are local diffeomorphisms (the implicit function theorem solves for the nearby return time); thus, $\H_T$ is indeed an \'etale Lie groupoid. From completeness, it follows that $\H_\mathcal{T}$ is Morita equivalent to the full monodromy groupoid, and hence, by Proposition~\ref{Prop:ReebGpd}, with the flow groupoid as well. The ten-dimensional seven-slice model is a noncompact atlas with explicit \'etale return maps, however the induced stacky multiplication on the \'etale presentation is generally represented by a \textbf{bibundle} rather than by a strict multiplication of atlas points. As we explain after Proposition~\ref{Prop:ReebGpd} above, that the groupoid of bigons of the Lie 2-groupoid $\mathcal{D}_\bullet$ of Subsection~\ref{ssec:Duskin} is a foliation groupoid Morita equivalent to~\eqref{Eq:HolGpd} suggests that the Lie 2-groupoid we are looking for can be constructed by restricting $\mathcal{D}_\bullet$ to $\mathcal{T}$. In the sequel, we omit the inclusion $\iota_{\mathcal{T}}$ when no confusion arises. 

\paragraph{The Lie 2-groupoid ---} Set $G_0:=S^5$ and $G_1:=\mathcal{T}$, with face maps $d_0=s$, $d_1=t$ and degeneracy $s_0=u$. Set now 
$$G_2:=\lbrace (\tau;\gamma_0,\gamma_1,\gamma_2)\in\Rr\times\mathcal{T}^3\mid s(\gamma_2)=t(\gamma_0),\ \Phi_{R^\lambda}^\tau(\gamma_1)=\gamma_2\gamma_0\rbrace,$$
with face maps $d_n(\tau;\gamma_0,\gamma_1,\gamma_2)=\gamma_n$, and degeneracies
$$s_0(\gamma)=\big(0;\gamma,\gamma,u\circ t(\gamma)\big),\qquad s_1(\gamma)=\big(0;u\circ s(\gamma),\gamma,\gamma).$$
For $m\geq 3$, let $G_m$ consist of families $(\gamma_{\mu\nu})_{0\leq \mu<\nu\leq m}\subset\mathcal{T}$ and $(\tau_{\eta\mu\nu})_{0\leq\eta<\mu<\nu\leq m}\subset\Rr$ such that
$\Phi_{R^\lambda}^{\tau_{\eta\mu\nu}}(\gamma_{\eta\nu})=\gamma_{\eta\mu}\gamma_{\mu\nu}$ and
\begin{equation}\label{eq:cocycle}
\tau_{\eta\mu\nu}-\tau_{\epsilon\mu\nu}+\tau_{\epsilon\eta\nu}-\tau_{\epsilon\eta\mu}=0\qquad(\epsilon<\eta<\mu<\nu).
\end{equation}
Faces and degeneracies are those of the 3-coskeleton.

\begin{remark}\label{Rmk:periods}
Condition \eqref{eq:cocycle} is not implied by the edge equations; these only imply \eqref{eq:cocycle} up to a period.
\end{remark}

\begin{theorem}\label{Theo:G}
Thus defined, $G_\bullet$ is a Lie 2-groupoid.
\end{theorem}
\begin{proof}
The 1-horn maps are $s\circ\iota_\mathcal{T}$ and $t\circ\iota_\mathcal{T}$ which are submersive by Proposition \ref{Prop:Transversal}. Consider the horn $\Lambda^2_1(G_\bullet)$ whose elements are pairs of composable arrows $(\gamma_2,\gamma_0)\in\mathcal{T}\times_{S^5}\mathcal{T}$. To find a filler in $G_2$ is to find a solution $(\tau,\gamma_1)$ of $\gamma_1=\Phi_{R^\lambda}^{-\tau}(\gamma_2\gamma_0)$, which always exist by completeness. Near a given solution, transversality and the implicit function theorem give a unique smooth $(\tau,\gamma_1)$; hence, $G_2$ is a smooth 15-dimensional manifold and $G_2\to\Lambda^2_1(G_\bullet)$ is a surjective local diffeomorphism. The same argument applies to the other two horns, as by \eqref{eq:flow} the other two horns amount to solving
$$\Phi_{R^\lambda}^{\tau}(\gamma_2^{-1}\gamma_1)=\gamma_0,\qquad \Phi_{R^\lambda}^{\tau}(\gamma_1\gamma_0^{-1})=\gamma_2.$$

\noindent For a 3-horn, three faces are given. The six edges are thus predetermined, and \eqref{eq:cocycle} determines the fourth parameter. The fourth edge equation then holds by \eqref{eq:flow} and associativity, so 3-horns have unique fillers in $G_3$. The higher conditions follow from coskeletality.
\end{proof}

\noindent Note that in spite of $G_2\to\Lambda^2_n(G_\bullet)$ being a local diffeomorphism, it is in general \emph{not} a covering map: the number of sheets of $\mathcal{T}$ met by an orbit varies from orbit to orbit.

\begin{theorem}\label{Theo:Morita}
The 2-groupoid $G_\bullet$ of Theorem~\ref{Theo:G} is Morita equivalent to the Lie 2-groupoid $\mathcal{D}_\bullet$ of Subsection~\ref{ssec:Duskin}.
\end{theorem}
\begin{proof}
The map $\phi:\mathcal{T}\times\Rr\to\mathcal{D}_1=\Spin(4)\times S^5:(\gamma,\tau)\mapsto\Phi_{R^\lambda}^\tau (\gamma)$, is a local diffeomorphism by transversality and surjective by completeness. Let $\mathcal{D}'_\bullet$ be the pullback of $\mathcal{D}_\bullet$ along $\phi$: $\mathcal{D}'_0=S^5$, $\mathcal{D}'_1=\mathcal{T}\times\Rr$, with unit $(u,0)$, and for $m\geq 2$, $\mathcal{D}'_{m}$ is determined by $\mathcal{D}_m$ together with lifts for each edge to $\mathcal{D}'_1$. By construction $\mathcal{D}'_\bullet\to \mathcal{D}_\bullet$ is a hypercover.

\noindent Define $\mathcal{D}'_\bullet\to G_\bullet$ by the projection $(\gamma,\tau)\mapsto\gamma$ at the level of 1-simplices. On each 2-simplex with parameter $\tau'$ in $\mathcal{D}'_2$ with edge lifts $(\gamma_n,\tau_n)$, define 
$$\hat\tau=\tau'-\tau_0+\tau_1-\tau_2 .$$
Then $\Phi_{R^\lambda}^{\hat{\tau}}(\gamma_1)=\gamma_2\gamma_0$ by \eqref{eq:flow}. The correction is a coboundary in $\tau$, so \eqref{eq:cocycle} is preserved. The map $\mathcal{D}'_1\to G_1$ is clearly a surjective submersion, and a 2-simplex of $\mathcal{D}'_\bullet$ is precisely a 2-simplex of $G_\bullet$ with lifts of its edges, since $\tau'$ is recovered from $\hat\tau$ and the $\tau_i$. So, $\mathcal{D}'_\bullet\to G_\bullet$ is also a hypercover and the result follows.
\end{proof}

\noindent The effort of building $G_\bullet$ pays off in that $d\lambda\in\Omega^2(\Ss(T^*\Spin(4)))$ is basic for the Reeb flow and induces thus exact symplectic forms on the transversal charts (see, e.g.~\cite{Geiges2008}); moreover, these forms are preserved by the \'etale transition maps.
\begin{theorem}\label{Theo:sympGpd}
$\omega=\iota_\mathcal{T}^*d\lambda$ is a multiplicative symplectic form on $G_1=\mathcal{T}$, and the units are Lagrangian. Hence, $G_\bullet$ is a symplectic 2-groupoid.
\end{theorem}
\begin{proof}
$\omega$ is closed, and non-degenerate because $\ker d\lambda=\Rr R^\lambda$ is transverse to $\mathcal{T}$. Since $\lambda$ is invariant under the flow and $\lambda(R^\lambda)=1$, pulling back $\Phi_{R^\lambda}^\tau\circ d_1=m\circ (d_2,d_0)$ on $G_2$, where $\tau$ varies, and using the multiplicativity of $\lambda$ gives
$$d_0^*\iota_\mathcal{T}^*\lambda-d_1^*\iota_\mathcal{T}^*\lambda+d_2^*\iota_\mathcal{T}^*\lambda=d\tau.$$
Applying the exterior derivative $d$ yields $d_0^*\omega-d_1^*\omega+d_2^*\omega=0$ and the multiplicativity of the symplectic form. Lastly, $u^*\lambda=0$, and $\dim S^5=\tfrac12\dim T$.
\end{proof}

\noindent The source and target of the contact groupoid are Jacobi maps up to sign~\cite{crainic_zhu}, and pull-backs of functions on $S^5$ are Reeb-basic. Consequently, either $s\circ\iota_\mathcal{T}$ or $t\circ\iota_\mathcal{T}$ is a symplectic realization of $S^5$ and the other an anti-symplectic one, depending on sign conventions.

\noindent For an arbitrary $\gamma\in\Spin(4)\times S^5$ with $r_\pm=\vert x_\pm\vert>0$ and target sheet $\mathcal{T}_a^\pm$, put $A_\pm:=\langle a,g_\pm\rangle$, $B_\pm:=\langle a,g_\pm x_\pm\rangle/r_\pm$. If $(A_\pm,B_\pm)\neq(0,0)$, the return times are
$$\tau_n=\frac{\operatorname{atan2}(-A_\pm,B_\pm)+2\pi n}{r_\pm},\qquad n\in\mathbb{Z}.$$
For the target sheet $\mathcal{T}_0$ the return equation
$$\langle\log(g_+ e^{\tau x_+}),x_+\rangle+\langle\log(g_-e^{\tau x_-}),x_-\rangle=0,$$
with $\log$ the inverse of $\exp$ on $\lbrace\vert\xi\vert<\pi/2\rbrace$, is transcendental. The left side of the latter is strictly increasing on each interval where it is defined, by the positivity used in Proposition \ref{Prop:Transversal}; therefore, each interval contains at most one return.

\begin{remark}
The six sheets $\mathcal{T}_a^\pm$ already form a complete transversal and suffice for an \'etale presentation of the stack of arrows. The seventh sheet $\mathcal{T}_0$ is needed to induce the simplicial structure without ever recurring to \emph{stacky morphisms}; indeed, no $\mathcal{T}_a^\pm$ admits a global unit, since sources in $\mathcal{T}_a^\pm$ satisfy $x_\pm\neq0$. The sheets are immersed and may meet one another.

\noindent Among the separate fixed linear tests on each quaternionic factor, using positive crossings, three per factor are necessary: the common orthogonal complement of two testing quaternions contains a plane, whose great circle has the form $ge^{\tau v}$ and is invisible to both tests, while on the leaf with $x_-=0$ the tests on the second factor never have positive derivative. We do not claim however that, because of this, seven is the minimal number of components.
\end{remark}




\bibliographystyle{plain}
\bibliography{template}

\end{document}